\documentclass[sn-mathphys]{JORSC-jnl}

\jyear{2023}%

\theoremstyle{thmstyleone}%
\newtheorem{theorem}{Theorem}
\newtheorem{proposition}{Proposition}

\newtheorem{corollary}{Corollary}%
\newtheorem{lemma}{Lemma}%
\theoremstyle{thmstylethree}%
\newtheorem{definition}{Definition}%
\newtheorem{remark}{Remark}%
\newtheorem{example}{Example}%
\usepackage{latexsym,amsfonts,amsmath,epsfig,amssymb,mathrsfs,bbding}
\usepackage{indentfirst}
\usepackage{epstopdf}
\begin{document}
\renewcommand{\qedsymbol}{}
\title[Existence of optimal points with respect to improvement sets]{Existence of optimal points with respect to improvement sets without compactness assumptions}


\author*[1]{Yu Han}\email{hanyumath@163.com}
\affil[1]{\orgdiv{School of Statistics and Data Science}, \orgname{Jiangxi University of Finance and Economics}, \orgaddress{ \city{Nanchang} \postcode{330013}, \state{Jiangxi}, \country{China}}}

\equalcont{This work was supported by the National Natural Science Foundation of China [11801257] and the Natural Science Foundation of Jiangxi Province [20232BAB211012].}


\abstract{In this paper, we study the existence of optimal points with respect to improvement sets in vector optimization. By virtue of the oriented distance function, we introduce the $E$-containment radius $\delta_E(P)$ of a convex cone $P$ and the dual margin $D(E)$ of the improvement set $E$, and establish their basic properties. We show that $E^{\#}\ne\emptyset$ if and only if $D(E)>0$, if and only if there exist a convex cone $P$ with $P\ne Y$ and $\delta>0$ such that $\delta B_Y+E\subseteq P$. Based on these characterizations, we obtain existence theorems for $E$-optimal points, $E$-Henig proper optimal points and $E$-strictly optimal points, without relying on compactness conditions. In particular, we prove that every $E$-improvement chain is finite under suitable boundedness assumptions, which yields $E$-optimal points via a greedy construction. We also provide sufficient conditions for the existence of $E$-optimal and $E$-Henig proper optimal points by means of scalarization. Two examples are provided to illustrate the main results.}




\maketitle

\section{Introduction}\label{sec1}
Decision problems involving several conflicting criteria cannot, as a rule, be settled by a single scalar objective, and for this reason the ordering structure of the underlying space is central to vector optimization. With respect to the order induced by a convex cone, an improvement set collects all the directions that are a priori regarded as genuine improvements: formally, such a set is invariant under translations by elements of the cone (the free disposal property) and does not contain the origin. Improvement sets were brought into optimization by Chicco et al. \cite{Chicco2011}, who worked in finite-dimensional spaces, defined $E$-optimality by means of an improvement set $E$, and examined the existence of $E$-optimal points. Their notion of $E$-optimal point was later carried over by Guti\'errez, Jim\'enez and Novo \cite{GJN2012} to Hausdorff locally convex topological vector spaces, where scalar characterizations of $E$-optimal and weak $E$-optimal solutions were established. A particular appeal of the concept is its generality: the notion of E-optimal solutions defined via improvement sets offers a unified framework that subsumes several key concepts in optimization theory, such as:   optimal points and approximate optimal solutions in scalar optimization;   efficient, weakly efficient, and approximately efficient solutions in vector optimization; and   Pareto equilibria and their approximate analogues (see \cite{Chicco2011,GJN2012}).

The study of optimality with respect to improvement sets has since developed into an active research area. In the spirit of classical proper efficiency originating from Henig's work \cite{Henig1982}, several properness notions relative to an improvement set have been proposed: $E$-Benson proper efficiency by Zhao and Yang \cite{ZY2015}, who established scalarization and Lagrange multiplier theorems for vector optimization problems with set-valued maps; $E$-super efficient points by Zhou, Yang and Zhao \cite{Zhou2016}, together with the corresponding scalarization and multiplier results; and $E$-strictly optimal points by Guo and Bai \cite{GB}, who also clarified the links with other properness concepts based on improvement sets. Characterizations of solution sets through scalarization were derived by Lalitha and Chatterjee \cite{Lalitha2015}, along with Painlev\'e--Kuratowski convergence of the $E$-optimal and weak $E$-optimal solution sets, and, in real linear spaces without any topology, by Guti\'errez, Huerga, Jim\'enez and Novo \cite{GHJN2018}. Existence and convergence of $E$-optimal and weak $E$-optimal points were dealt with by Oppezzi and Rossi \cite{Oppezzi2016}. Interest has also grown in the qualitative behavior of the solution sets: stability was investigated by Mao, Wang and Han \cite{MWH} and by Han and Zhao \cite{HanZhao2023}, density and connectedness by Han \cite{Han2023}, and well-posedness of vector optimization problems via improvement sets by Han \cite{Han2026W}; as well-posedness presupposes solvability, that paper   supplied existence theorems for $E$-optimal and $E$-Henig proper optimal solutions, established there without compactness assumptions (Theorems 3.1 and 3.3 of \cite{Han2026W}).  

The aim of this paper is to make a further   study of the existence of optimal points with respect to improvement sets, which is a fundamental problem in the theory of vector optimization via improvement sets. Our approach is based on the oriented distance function, which has been widely used in vector optimization and set optimization (see \cite{Hiriart,Zaffaroni2003,KTZ15,XuLi2016,Han2022D, Chen2017, Jiménez2020, Jiménez2020B, Liu2009}). For a convex cone $P$ and a set $E\subseteq P$, we introduce the $E$-containment radius $\delta_E(P)$ of $P$ (Definition \ref{defdelta}), which measures how deeply the improvement set $E$ is contained in the cone $P$; we also introduce the dual margin $D(E)$ of $E$ (Definition \ref{defDE}). We show that these two quantities are closely related: $E^{\#}\ne\emptyset$ if and only if $D(E)>0$ (Proposition \ref{PwsB}), if and only if there exist a convex cone $P$ with $P\ne Y$ and $\delta>0$ such that $\delta B_Y+E\subseteq P$ (Theorem \ref{XAQW}); moreover, $D(E)$ can be computed in terms of the containment radius (Theorem \ref{Zwdc}). We also establish a formula expressing $\delta_E(P)$ by means of the oriented distance function (Proposition \ref{PdeltaAB} and Corollary \ref{CorDeltaEP}).

Based on the above tools, we obtain the following existence results, without relying on compactness conditions. First, when $D(E)>0$, we give a geometric sufficient condition for a point of $A$ to be $E$-optimal, and show that $O^E(A)=A$ whenever $\operatorname{diam}(A)<D(E)$ (Theorem \ref{DER}). Second, by introducing the notion of $E$-improvement chain (Definition \ref{defchain}), we prove that under a boundedness assumption every $E$-improvement chain is finite, and that a greedy construction yields an $E$-optimal point (Theorems \ref{QWS} and \ref{DSQe}). Third, for $f\in E^{\#}$, we show that the set $Q(f,\alpha)$ (Definition \ref{defQ}) consists of $E$-optimal points (Theorem \ref{TTDFxl}), and for $f\in E^{\#}\cap C^{\#}$ it consists of $E$-Henig proper optimal points (Theorem \ref{HenigQ}); furthermore, $O_H^E(A)\ne\emptyset$ under a dilation-type condition on a closed convex pointed cone (Theorem \ref{OHEP}). Finally, for a base $B$ of $C$, we characterize the nonemptiness of $B^{st}\cap E^{\#}$ in terms of the containment radius (Theorem \ref{BstEsharp}), and prove the existence of $E$-strictly optimal points (Theorem \ref{OFE}).

The rest of the paper is organized as follows. In Section 2, we recall some notations, definitions and remarks that are needed in the sequel. In Section 3, we establish some basic properties of the oriented distance function, the $E$-containment radius and the dual margin. In Section 4, we present the main existence results for $E$-optimal points, $E$-Henig proper optimal points and $E$-strictly optimal points.

\section{Preliminaries}\label{sec2}
In this paper, \(Y\) is always a normed vector space. The closed unit ball of \(Y\) is denoted by \(B_Y\), and the open unit ball of \(Y\) is denoted by \(B_Y^0:=\{y\in Y:\|y\|<1\}\). Let \(C \subseteq Y\) be a convex, closed, pointed cone with nonempty interior. The distance between \(x\) and \(y\) is denoted by \(d(x,y)=\|x-y\|\). For \(D\subseteq Y\), set
\[
\operatorname{cone}(D)=\{td:t\geq 0,\ d\in D\},
\]
and
\[
\operatorname{cone}^0(D)=\{td:t>0,\ d\in D\}.
\]
The family of neighborhoods of \(0\in Y\) is denoted by \(N(0)\). The topological interior and closure of a set \(A\) are denoted by \(\operatorname{int}A\) and \(\operatorname{cl}A\), respectively. Let \(Y^*\) be the topological dual space of \(Y\), and let \(C^*\) be defined by
\[
C^*=\left\{f\in Y^*: f(c)\geq 0,\ \forall c\in C\right\}.
\]
The quasi-interior of \(C^*\) is denoted by \(C^\#\), that is,
\[
C^\#=\left\{f\in Y^*: f(c)>0,\ \forall c\in C\backslash\{0\}\right\}.
\]

A nonempty set \(A\subseteq Y\) is called \(C\)-bounded if, for every neighborhood \(U\) of \(0\in Y\), there exists \(t>0\) such that \(A\subseteq tU+C\).

\begin{definition} \cite{Gong2001} A nonempty convex subset \(B\) of the cone \(C\) is called a base of \(C\) if \(0\notin \operatorname{cl}(B)\) and
	\[
	C=\operatorname{cone}(B):=\{tb:t\geq 0,\ b\in B\}.
	\]
\end{definition}

\begin{definition} \label{Bstdef} \emph{(see \cite{ChengFu1999})} Let \(B\) be a base of \(C\). Define
	\[
	B^{st}=\left\{f\in Y^*: \text{there exists } t>0 \text{ such that } f(b)\geq t,\ \forall b\in B\right\}.
	\]
\end{definition}

\begin{remark} \label{Bstrem} By Proposition 2.1 of \cite{ChengFu1999}, \(B^{st}\neq\emptyset\) and \(B^{st}\subseteq C^\#\subseteq C^*\). Moreover, a nonzero \(f\in Y^*\) satisfies \(f\in B^{st}\) if and only if there exists \(U\in N(0)\) such that \(f(y)\leq 0\) for all \(y\in U-B\).
\end{remark}

A nonempty set \(E\subseteq Y\) is called an improvement set with respect to \(C\) if \(E=E+C\) and \(0\notin E\). For brevity, such a set \(E\) is called a \(C\)-i.s. 
Let \(E\) be a \(C\)-i.s. Define \(E^*\) by
\[
E^*=\left\{f\in Y^*: f(x)\geq 0,\ \forall x\in E\right\},
\]
and define \(E^\#\) by
\[
E^\#=\left\{f\in Y^*: \inf_{x\in E}f(x)>0\right\}.
\]

\begin{remark} \label{BHEC} If \(E\) is convex, then the separation theorem for convex sets yields \(E^*\backslash\{0\}\neq\emptyset\). Moreover, \(E^*\subseteq C^*\), and if \(E\) is closed and convex, then \(E^\#\neq\emptyset\) (see Proposition 2.6 of \cite{GJN2012}).
\end{remark}

\begin{remark} \label{CRdc} Let \(\alpha>0\) and \(\beta>0\). For any \(f\in E^\#\) and \(g\in E^\#\cap C^\#\), it is easy to verify that \(\alpha f+\beta g\in E^\#\cap C^\#\).
\end{remark}

\begin{definition} \label{def3.1} Let \(A\) be a nonempty subset of \(Y\), let \(E\) be a \(C\)-i.s., and let \(B\) be a base of \(C\). A point \(a\in A\) is said to be
	\begin{itemize}
		\item[(i)] \emph{\cite{GJN2012}} an \(E\)-optimal point of \(A\) (\(a\in O^E(A)\)) if
		\[
		(a-E)\cap A=\emptyset.
		\]
		\item[(ii)] \emph{\cite{GB}} an \(E\)-strictly optimal point of \(A\) with respect to \(B\) (\(a\in O_{FE}^E(A,B)\)) if there exists a neighborhood \(U\in N(0)\) such that
		\[
		\operatorname{cl}\left(\operatorname{cone}(A+E-a)\right)\cap(U-B)=\emptyset.
		\]
		\item[(iii)] \emph{\cite{Han2026W}} an \(E\)-Henig proper optimal point of \(A\) (\(a\in O_H^E(A)\)) if there exists a convex and pointed cone \(C_1\) such that \(C\backslash\{0\}\subseteq\operatorname{int}C_1\) and
		\[
		(A+E-a)\cap\left(-C_1\backslash\{0\}\right)=\emptyset.
		\]
	\end{itemize}
\end{definition}

\begin{remark} \label{DEFAB} It follows from Remark 3.2 of \cite{GB} that \(a\in O_{FE}^E(A,B)\) if and only if there exists a neighborhood \(U\in N(0)\) such that
	\[
	\operatorname{cone}(A+E-a)\cap(U-B)=\emptyset.
	\]
\end{remark}

\section{The oriented distance function and related quantities}\label{sec3}

\begin{definition} \emph{(see \cite{Hiriart})} For a set \(A\subseteq Y\), the oriented distance function \(\Delta_A:Y\to\mathbb{R}\cup\{\pm\infty\}\) is defined by
	\[
	\Delta_A(x)=d_A(x)-d_{Y\backslash A}(x),
	\]
	with \(d_\emptyset(x)=+\infty\), where
	\[
	d_A(x)=\inf_{a\in A}\|x-a\|.
	\]
\end{definition}

We next recall some basic properties of the oriented distance function.

\begin{proposition} \label{DTxzz} \emph{(\cite{Zaffaroni2003, KTZ15, XuLi2016})}
	Let \(A\subseteq Y\) be nonempty and \(A\neq Y\). Then:
	\begin{itemize}
		\item[(i)] \(\Delta_A\) is real-valued and \(1\)-Lipschitz. Moreover, its sign characterizes the position of \(y\) relative to \(A\),
		\[		\Delta_A(y)<0 \iff y\in\operatorname{int}A,	\] 
	\[	\Delta_A(y)=0 \iff y\in\partial A, \] 
		\[	\Delta_A(y)>0 \iff y\in\operatorname{int}A^c.
		\]
		
		\item[(ii)] If \(A\) is closed, then
		\[
		A=\left\{y\in Y:\Delta_A(y)\leq 0\right\}.
		\]
		
		\item[(iii)] If \(A\) is a cone, then \(\Delta_A\) is positively homogeneous; if \(A\) is convex, then \(\Delta_A\) is convex; and if \(A\) is a convex cone, then \(\Delta_A\) is nonincreasing with respect to the ordering induced on \(Y\), i.e., for \(y_1,y_2\in Y\),
		\[
		y_1-y_2\in A \;\Rightarrow\; \Delta_A(y_1)\leq\Delta_A(y_2).
		\]
	\end{itemize}
\end{proposition}

\begin{remark} \label{SQBY} By Proposition \ref{DTxzz}(iii), if \(A\) is a convex cone, then
	\[
	\Delta_A(x+y)\leq\Delta_A(x)+\Delta_A(y),\quad \forall x,y\in Y.
	\]
\end{remark}

\begin{lemma} \label{dA-BY} \cite{Han2022D} The following statements hold:
	\begin{itemize}
		\item[(i)] If \(\delta>0\), then
		\[
		d_A(y)\geq\delta \;\Leftrightarrow\; \left(y+\delta B_Y^0\right)\cap A=\emptyset.
		\]
		\item[(ii)] If \(\delta\geq 0\) and \(y\in\delta B_Y+A\), then
		$ d_A(y)\leq\delta.$
	\end{itemize}
\end{lemma}

\begin{lemma} \label{YLLQW} Let $A$ and $B$ be two  nonempty proper subsets of $Y$. If there exists   $\delta>0$  such that $\delta {B_Y} + B \subseteq A$, then $\mathop {\sup }\limits_{b \in B} {\Delta _A}\left( b \right) \le  - \delta $.	
\end{lemma}
\emph{Proof} For any  $b \in B$, due to $\delta {B_Y} + b \subseteq \delta {B_Y} + B \subseteq A$, we have $\left( {\delta {B_Y} + b} \right) \cap (Y\backslash A) = \emptyset $. It follows from Lemma \ref{dA-BY}(i) that  ${d_{Y\backslash A}}(b) \ge \delta  > 0$, and so ${\Delta _A}(b) =  - {d_{Y\backslash A}}(b) \le  - \delta $. By the arbitrariness of $b \in B$, we have 
$\mathop {\sup }\limits_{b \in B} {\Delta _A}\left( b \right) \le  - \delta $.	
This completes the proof.   \hfill$\Box$

\begin{definition} \label{defdelta} Let \(A,B\subseteq Y\) be nonempty with \(A\subseteq B\). Define the ``\(A\)-containment radius'' of \(B\) by
	\[
	\delta_A(B):=\sup\{\delta\ge 0 : \delta B_Y+A\subseteq B\}.
	\]
	In particular, for a convex cone \(P\subseteq Y\) and a nonempty set \(E\subseteq P\), the quantity
	\[
	\delta_E(P):=\sup\{\delta\ge 0 : \delta B_Y+E\subseteq P\}
	\]
	is called the ``\(E\)-containment radius'' of \(P\).
\end{definition}

\begin{remark}  \label{RdDFxl}  Let  \(P\subseteq Y\)  be a   cone. If there exists $\delta\ge 0$  such that $\delta B_Y+E\subseteq P$, then $	C\subseteq \operatorname{cl}P$.  In fact,  let \(c\in C\) be arbitrary. Fix \(e\in E\). Since \(C\) is a cone, for every positive integer \(n\), we have
	$	n c\in C.$	Hence $	e+n c\in E+C=E.	$
	By the condition \(\delta B_Y+E\subseteq P\), for every \(b\in B_Y\), we have
	$	e+n c+\delta b\in P.$
	Since \(P\) is a cone,  we get 
	\[
	\frac{1}{n}e+c+\frac{\delta}{n}b\in P.
	\]
	Letting \(n\to\infty\), and using the boundedness of \(b\in B_Y\), we obtain
	\[
	\frac{1}{n}e+c+\frac{\delta}{n}b\to c.
	\]
	Thus $	c\in \operatorname{cl}P.$
	Since \(c\in C\) was arbitrary, it follows that
	$	C\subseteq \operatorname{cl}P.$
\end{remark}

\begin{proposition} \label{PdeltaAB} Let \(A\subseteq B\subseteq Y\) with \(A\neq\varnothing\) and \(B\neq Y\). Then
	\[
	\delta_A(B)=\inf_{a\in A}d_{Y\setminus B}(a)=-\sup_{a\in A}\Delta_B(a).
	\]
	Moreover, if \(B\) is closed, then \(\delta_A(B)B_Y+A\subseteq B\).
\end{proposition}
\emph{Proof} Set $S:=\{\delta\ge 0:\ \delta B_Y+A\subseteq B\}$. Then  $\delta_A(B)=\sup S$.
Take any \(\delta\in S\). If there exists \(a_0 \in A\) such that \(\delta>d_{Y \setminus B}(a_0)\), then   there exists \(z_0 \in Y\setminus B\) such that
$	\|z_0 -a_0\|<\delta.$
Hence \(z_0 \in a_0+\delta B_Y\). Due to \(a_0 \in A\) and \(\delta\in S\), we have
\[
a_0 +\delta B_Y\subseteq A+\delta B_Y\subseteq B.
\]
Thus \(z_0 \in B\), which contradicts \(z_0 \in Y\setminus B\). Therefore, for every \(a\in A\), we have
$	\delta\le d_{Y \setminus B}(a).$
Consequently,  $	\delta\le \inf_{a\in A} d_{Y \setminus B}(a).$
Since \(\delta\in S\) was arbitrary, we obtain
\begin{equation}\label{DzaB1}
	\delta_A(B)=\sup S\le \inf_{a\in A}d_{Y \setminus B}(a).  
\end{equation}

Take any \(0\le\delta<\inf_{a\in A}d_{Y \setminus B}(a)\). Take any
$	y\in A+\delta B_Y.$
Then there exists \(a' \in A\) such that \(y\in a'+\delta B_Y\), that is,
$	\|y-a'\|\le \delta.$
If \(y\notin B\), then 
\begin{equation}\label{DzaB2}
	d_{Y \setminus B}(a')\le \|y-a'\|\le \delta. 
\end{equation}
But \(\delta<\inf_{a\in A} d_{Y \setminus B}(a)\le d_{Y \setminus B}(a')\),  which contradicts (\ref{DzaB2}). Hence   \(y\in B\). Therefore
$	A+\delta B_Y\subseteq B,$
that is, \(\delta\in S\). Thus every nonnegative number smaller than \(\inf_{a\in A}d_{Y \setminus B}(a)\) belongs to \(S\), and hence
\[
\delta_A(B)=\sup S\ge \inf_{a\in A}d_{Y \setminus B}(a).  
\]
Combining this with   (\ref{DzaB1}), we obtain
\begin{equation}\label{DzaB3}
	\delta_A(B)=\inf_{a\in A}d_{Y \setminus B}(a).  
\end{equation}
Since \(A\subseteq B\), for every \(a\in A\), we have $	\Delta_B(a)=-d_{Y\setminus B}(a)$.
Hence
\[
\sup_{a\in A}\Delta_B(a)
=\sup_{a\in A}\bigl(-d_{Y \setminus B}(a)\bigr)
=-\inf_{a\in A}d_{Y \setminus B}(a).
\]
This together with  (\ref{DzaB3})  implies that 
\[
\delta_A(B)
=\inf_{a\in A}d_{Y\setminus B}(a)
=-\sup_{a\in A}\Delta_B(a).  
\]

By  (\ref{DzaB3}), let
\[
\delta_0:=\delta_A(B)=\inf_{a\in A}d_{Y\setminus B}(a).
\]
It suffices to prove that \(\delta_0\in S\), that is, $	A+\delta_0B_Y\subseteq B.$
Take any \(z\in A\) and any \(y\in z+\delta_0B_Y\). Then
$	\|y-z\|\le \delta_0.$
Suppose, for contradiction, that \(y\notin B\). Since \(B\) is closed,   there exists \(r>0\) such that
$	B(y,r)\subseteq Y\setminus B.$
If \(y=z\), then \(y=z\in A\subseteq B\), which contradicts \(y\notin B\). Hence \(y\neq z\). Choose
$	0<\varepsilon<\min\{r,\|y-z\|\},$
and set
\[
y_\varepsilon:=y+\varepsilon\frac{z-y}{\|z-y\|}.
\]
Then
$	\|y_\varepsilon-y\|=\varepsilon<r,$
so \(y_\varepsilon\in B(y,r)\subseteq Y\setminus B\), that is, \(y_\varepsilon\notin B\). Thus,
\begin{equation}\label{DzaB4}
	d_{Y\setminus B}(z)\le	\|z-y_\varepsilon\|
	=\|z-y\|-\varepsilon
	<\|z-y\|\le \delta_0.
\end{equation}
But \(\delta_0=\inf_{a\in A}d_{Y\setminus B}(a)\le d_{Y\setminus B}(z)\), which contradicts (\ref{DzaB4}).  Therefore \(y\in B\).
Hence
$	A+\delta_0B_Y\subseteq B.$
That is, \(\delta_0=\delta_A(B)\in S\).   This completes the proof.   \hfill$\Box$

\begin{corollary} \label{CorDeltaEP} Let \(P\neq Y\) be a convex cone and let \(E\subseteq P\) be nonempty. Then
	\[
	\delta_E(P)=\inf_{e\in E}d_{Y\setminus P}(e)=-\sup_{e\in E}\Delta_P(e).
	\]
	Moreover, if \(P\) is closed, then \(\delta_E(P)B_Y+E\subseteq P\).
\end{corollary}

\begin{remark} \label{Rdelta} By Corollary \ref{CorDeltaEP}, $\delta_E(P)>0$ if and only if $\sup_{e\in E}\Delta_P(e)<0$, that is, if and only if $E$ lies in the interior of $P$ with a margin that is uniform over $E$, in the sense that $E+\delta B_Y\subseteq P$ for some $\delta>0$. Geometrically, $\delta_E(P)$ is the largest radius $\delta\ge0$ for which the $\delta$-neighborhood of $E$ remains contained in the cone $P$.  If $P$ is closed, this largest radius is attained, i.e., $\delta_E(P)B_Y+E\subseteq P$. Observe that $\delta_E(P)>0$ forces $\operatorname{int}P\neq\emptyset$, whereas no such requirement is needed for the mere definition of $\delta_E(P)$.
\end{remark}

\begin{definition} \label{defbarbeta} Let \(P\subseteq Y\) be a convex cone and let \(A\subseteq Y\) be nonempty. Define
	\[
	\bar\beta_P(A):=\sup_{a\in A}\Delta_P(a)\in\mathbb R\cup\{+\infty\}.
	\]
\end{definition}

\begin{remark} \label{AQWD}   Let   \(A\subseteq Y\) be nonempty.  It is easy to see that 
	\[
	A\ \text{is }P\text{-bounded}
	\iff
	\sup_{a\in A}d_P(a)<+\infty
	\iff
	\bar\beta_P(A)=\sup_{a\in A}\Delta_P(a)<+\infty.
	\]
\end{remark}

\begin{definition} \label{defDE}   Let  $	S_{Y^*}:=\{f\in Y^*:\|f\|=1\}.$   The dual margin of \(E\) is defined by
	\[
	D(E):=\sup_{\substack{f\in S_{Y^*}}}\inf_{e\in E}f(e),
	\]
	where the right-hand side is allowed to take extended real values.
	
	If  $E^{\#}\cap C^{\#} \neq\varnothing$,   \(D_C(E)\) is defined by
	\[
	D_C(E):=\sup\left\{\inf_{e\in E}f(e):\ f\in E^{\#}\cap C^{\#} \cap S_{Y^*}\right\}.
	\]
	
\end{definition}

\begin{remark} \label{WEXEQ}  If 	\(E^*\neq\varnothing\), then \[
	D(E)  =\sup_{\substack{f\in {E^*} \cap S_{Y^*} }}\inf_{e\in E}f(e) \ge 0.
	\]
	If $E^{\#}\cap C^{\#} \neq\varnothing$, it is clear that  $D_C(E) \le D(E)$.
\end{remark}

\begin{proposition}  \label{PwsB} Let \(E\) be a \(C\)-improvement set. Then 
	\(E^{\#}\neq\varnothing\) if and only if \(D(E)>0\).
\end{proposition}
\emph{Proof}  	By definition,
\[
E^{\#}=\{f\in Y^*:\inf_{e\in E}f(e)>0\}.
\]
If \(E^{\#}\neq\varnothing\), take \(f\in E^{\#}\). Since \(f\neq 0\) (otherwise \(\inf_{e\in E}f(e)=0\)), let \(f_0=f/\|f\|\). Then \(\|f_0\|=1\) and
\[
\inf_{e\in E}f_0(e)=\frac{1}{\|f\|}\inf_{e\in E}f(e)>0.
\]
Hence \(D(E)\ge  \inf_{e\in E}f_0(e)>0\).

Conversely, if \(D(E)>0\), then   there exists \(f\in Y^*\) with \(\|f\|=1\) such that
\[
\inf_{e\in E}f(e)>0.
\]
Thus \(f\in E^{\#}\),  and  so \(E^{\#}\neq\varnothing\). 
This completes the proof.   \hfill$\Box$

\begin{remark}   \label{RXEQ}  Assume that \(E^{\#}\neq\varnothing\)
	and choose \(e_0\in E\).  For any    \(f \in E^{\#}\) with   \(\|f\|=1\), we have
	$ \inf_{e\in E}f(e)\le f (e_0)\le \|e_0\|. $
	This together with  Proposition  \ref{PwsB}  implies that 
	\[
	0 < D(E)  =   \sup_{\substack{f\in {E^{\#}}\cap S_{Y^*}}}\inf_{e\in E}f(e)    \le \|e_0\|<\infty.
	\]
	Therefore, when \(E^{\#}\neq\varnothing\), \(D(E)\) is a positive finite real number.
\end{remark}

\begin{theorem} \label{Zwdc}  The following statements are true:
	\begin{itemize}
		\item[(i)] If $0 \notin {\rm{cl}}E$ and $E$ is convex, then there exists  \(f_0\in E^{\#}\) with $\|f_0\| =1$ such that
		$$D(E) = d(0,E)= \inf_{e\in E}f_0(e) >0 ,$$
		where $d(0,E)= \inf_{e\in E} \|e\| $.
		
		\item[(ii)] 	 Let $P$ be a convex cone  with  \(P\neq Y\)  and   \(\delta_E(P)>0\),   and \(f\in {P^*}\backslash \left\{ 0 \right\} \).  Then 	\[
		\delta_E(P)\le \frac{\inf_{e\in E}f(e)}{\|f\|}\le D(E).
		\]
		\item[(iii)] For every \(f\in E^{\#}\), let
		$	P_f:=\{y\in Y:f(y)\ge 0\}.$
		Then \(P_f\) is a closed convex cone, \(P_f\neq Y\), and
		\begin{equation}\label{CrtB+1}
			\delta_E(P_f) = \frac{\inf_{e\in E}f(e)}{\|f\|}.
		\end{equation}
		\item[(iv)] If \(E^{\#}\neq\varnothing\), then
		\[				D(E)				=   
		\sup_{\substack{f\in E^{\#}\cap S_{Y^*}}}\delta_E(P_f)
		=
		\sup_{\substack{f\in E^{\#}\cap S_{Y^*}}}\inf_{e\in E}f(e) =
		\sup_{\substack{P\subseteq Y\ \text{closed convex cone}\\E\subseteq P,\ P\neq Y}}\delta_E(P)
		\]
	\end{itemize}	
\end{theorem}
\emph{Proof}  (i). 	  It follows from  $0 \notin {\rm{cl}}E$  that $d(0,E)>0 $.
Take arbitrary \(f\in Y^*\) with \(\|f\|=1\), and arbitrary \(e\in E\). Then
$	f(e)\le \|f\|\|e\|=\|e\|.	$
Taking the infimum over \(e\in E\), we obtain
\begin{equation}\label{AQaB1}
	\inf_{e\in E}f(e)\le \inf_{e\in E}\|e\|=d(0,E).
\end{equation}
Taking the supremum over all \(f\) with \(\|f\|=1\), we get
\begin{equation}\label{AQaB+1}
	D(E) 	 =\sup_{\substack{f\in   S_{Y^*}}}\inf_{e\in E}f(e)   \le d(0,E).
\end{equation}

Let $	U:=\{y\in Y:\|y\|<d(0,E)\}. $  Then \(U\) is open and convex, and  
$	U\cap E=\varnothing.$
Applying  the separation theorem for convex sets to the open convex set \(U\) and the nonempty convex set \(E\), there exist a nonzero \(f\in Y^*\) and a real number \(\alpha\) such that
\begin{equation}\label{AQaB2}
	f(u)\le \alpha\le f(e),\qquad \forall u\in U,\ \forall e\in E.
\end{equation}
Since \(U=\{y\in Y:\|y\|<d(0,E)\}\), we have
\[
\sup_{u\in U}f(u)=\|f\|\,d(0,E).
\]
This together with   (\ref{AQaB2})   implies that 
\[
\|f\|\,d(0,E)\le \alpha\le \inf_{e\in E}f(e).
\]
Let  $	f_0:=\frac{f}{\|f\|}.$
Then \(\|f_0\|=1\), and
\begin{equation}\label{AQaB3}	d(0,E)\le \inf_{e\in E}f_0(e). 
\end{equation}
On the other hand,  we conclude from     (\ref{AQaB1})  that
 $$	\inf_{e\in E}f_0(e)\le d(0,E).	$$
Combining this with  (\ref{AQaB3}), we get
\[
D(E)\ge \inf_{e\in E}f_0(e)=d(0,E).
\]
This together with (\ref{AQaB+1})   implies that 
\[
D(E)=d(0,E) =  \inf_{e\in E}f_0(e).
\]

(ii).	Take any \(0<\delta<\delta_E(P)\). By the definition of \(\delta_E(P)\),  we have
$	\delta B_Y+E\subseteq P.	$
Fix an arbitrary \(e\in E\).  For any $\epsilon >0$,   there exists $b_\epsilon \in B_Y $  such that $f(b_\epsilon ) > \|f\| - \epsilon$.
Due to  \(e- \delta b_\epsilon \in \delta B_Y+E\subseteq P\) and \(f\in {P^*}\), we have 
\[
0\le f(e- \delta b_\epsilon )
=f(e)- \delta f(b_\epsilon)
< f(e)-\delta\|f\| + \delta  \epsilon.
\]
By the arbitrariness of $\epsilon >0$,   we have $	0\le  f(e)-\delta\|f\|$.
Therefore
\[
f(e)\ge \delta\|f\|,\qquad \forall e\in E,
\]
and so $ \inf_{e\in E}f(e)\ge \delta\|f\|.$
Letting \(\delta\uparrow\delta_E(P)\), we get
\[
\inf_{e\in E}f(e)\ge \delta_E(P)\|f\|,
\]
that is,
\begin{equation}\label{CrtB1}
	\delta_E(P)\le \frac{\inf_{e\in E}f(e)}{\|f\|}.
\end{equation}
Since \(\left\|\frac{f}{\|f\|}\right\|=1\), by the definition of \(D(E)\),
\begin{equation}\label{CrtB2}
	\frac{\inf_{e\in E}f(e)}{\|f\|}
	=
	\inf_{e\in E}\frac{f}{\|f\|}(e)
	\le D(E).
\end{equation}

(iii).  Let \(f\in E^{\#}\). It is clear that \(f\neq 0\). Let
\[
f_0:=\frac{f}{\|f\|},\qquad
\alpha:=\inf_{e\in E}f_0(e)>0.
\]
Define $P_f:=\{y\in Y:f_0(y)\ge 0\}.$
Then \(P_f\) is a closed convex cone. Since \(f_0\neq 0\), there exists \(y_0\in Y\) such that \(f_0(y_0)<0\), so \(y_0\notin P_f\).  This means that \(P_f\neq Y\).

For every \(e\in E\) and every \(b\in B_Y\), we have \(\|b\|\le 1\), hence
\[
f_0(b)\ge -\|f_0\|\|b\|\ge -1.
\]
Therefore
\[
f_0(e+\alpha b)
=f_0(e)+\alpha f_0(b)
\ge \alpha+\alpha(-1)=0.
\]
Thus
\[
e+\alpha b\in P_f,\qquad \forall e\in E,\ \forall b\in B_Y,
\]
that is, $ \alpha B_Y+E\subseteq P_f.$
By the definition of \(\delta_E(P_f)\),  we get 
\begin{equation}\label{CrtB3}
	\delta_E(P_f)\ge \alpha
	=\frac{\inf_{e\in E}f(e)}{\|f\|}.
\end{equation}

It follows from  (\ref{CrtB3})  that  $\delta_E(P_f) >0$.   
It is clear that \(f\in {P^*_f}\backslash \left\{ 0 \right\} \).  We conclude from  (\ref{CrtB1})  that                                                                                                                                                                                                                                                                                                                                                                                                                                                                                                                                                                                                                                                                                                                                                                                                                                                                                                                                                           
\[
\delta_E(P_f) \le \frac{\inf_{e\in E}f(e)}{\|f\|}.
\]

(iv).  By   \(E^{\#}\neq\varnothing\)  and Remark   \ref{RXEQ}, we have
\begin{equation}\label{CrtB4}
	0 < D(E)  =   \sup_{\substack{f\in {E^{\#}}\cap S_{Y^*}}}\inf_{e\in E}f(e)   <\infty.
\end{equation}
Due to (\ref{CrtB+1}) and (\ref{CrtB4}), we get
\[				D(E)				=    	\sup_{\substack{f\in E^{\#}\cap S_{Y^*}}}\inf_{e\in E}f(e)
= \sup_{\substack{f\in E^{\#}\cap S_{Y^*}}}\delta_E(P_f) .\]

Let $P$ be a closed convex cone  with \(E\subseteq P\) and \(P\neq Y\). If  \(\delta_E(P)=0\), it is clear that   \(\delta_E(P)=0< D(E)\).   If  \(\delta_E(P)>0\),  it follows from (\ref{CrtB1})  and  (\ref{CrtB2})  that \(\delta_E(P) 	\le D(E)\). Hence, we get 
\[				D(E)				\geq
\sup_{\substack{P\subseteq Y\ \text{closed convex cone}\\E\subseteq P,\ P\neq Y}}\delta_E(P) \]
On the other hand, for any \(f\in E^{\#} \cap S_{Y^*}\), we conclude from    (\ref{CrtB3})  that
$$\sup_{\substack{P\subseteq Y\ \text{closed convex cone}\\E\subseteq P,\ P\neq Y}}\delta_E(P) 	\geq  \delta_E(P_f)\ge  \frac{\inf_{e\in E}f(e)}{\|f\|} = \inf_{e\in E}f(e).
$$
By the arbitrariness of \(f\in E^{\#} \cap S_{Y^*}\) and (\ref{CrtB4}), we have
$$ \sup_{\substack{P\subseteq Y\ \text{closed convex cone}\\E\subseteq P,\ P\neq Y}}\delta_E(P) 	\geq   \sup_{\substack{f\in {E^{\#}}\cap S_{Y^*}}}\inf_{e\in E}f(e) = D(E).
$$
This completes the proof.   \hfill$\Box$

\begin{remark} \label{RZwdc}  By Theorem \ref{Zwdc}(i) and (iii), if $0 \notin {\rm{cl}}E$ and $E$ is convex, then there exists  \(f_0\in E^{\#}\) with $\|f_0\| =1$ such that
	$$D(E) = d(0,E)= \delta_E(P_{f_0})  .$$
	Thus the dual margin $D(E)$ coincides with the distance from $0$ to $E$ and with the $E$-containment radius of a suitable closed half-space cone $P_{f_0}$. This equality explains why $D(E)$ may be regarded as the ``margin'' with which the improvement set $E$ stays away from the origin.
\end{remark}

\begin{theorem} \label{XAQW}  ${E^\# } \ne \emptyset $ if and only if there exist a closed convex cone $P$ with $P \ne Y$ and $\delta>0$  such that $\delta {B_Y} + E \subseteq P$.	
\end{theorem}
\emph{Proof} $ \Leftarrow $. Since $\delta {B_Y} + E \subseteq P$ and $E\neq\varnothing$, for any $e_0\in E$ we have $e_0+\delta B_Y\subseteq P$, which shows that $E\subseteq\operatorname{int}P$ and, in particular, $\operatorname{int}P\neq\varnothing$. Since $P$ is a convex cone and $P \ne Y$, we have $0 \notin {\mathop{\rm int}} P$.
By the separation theorem for convex sets, applied to the point $0$ and the nonempty open convex set ${\mathop{\rm int}} P$, there exists $0 \ne f \in {Y^*}$ such that $f(y) \ge f\left( 0 \right) = 0$ for any $y \in {\mathop{\rm int}} P$.
Since $P$ is convex with nonempty interior, $P\subseteq\operatorname{cl}(\operatorname{int}P)$, and the continuity of $f$ implies
\begin{equation}\label{Xqs1} f(y) \ge 0,\quad \forall y \in P.
\end{equation}
Due to $f \ne 0$, there exists $y_0 \in \delta B_Y$  such that $f\left(y_0\right)<0$.
For any $e \in E$,  it follows from   ${y_0} + e \in \delta {B_Y} + E \subseteq P$
and  (\ref{Xqs1})  that  $f(e)+f\left(y_0\right)=f\left(e+y_0\right) \geq  0$, and so $f(e) \geq  -f\left(y_0\right)>0$. 
By the arbitrariness of  $e \in E$, we have $$\mathop {\inf }\limits_{e \in E} f(e) \ge  - f\left( {{y_0}} \right) > 0,$$
which yields $f \in E^ \#$.

$\Rightarrow$. Let $g \in E^{\#}$. Then there exists $\delta>0$  such that $\mathop {\inf }\limits_{e \in E} g(e) \ge \delta $. Let $P = \left\{ {y \in Y:g(y) \ge 0} \right\}$. It is clear that $P$ is a closed convex cone with $P\neq Y$. For any $b \in B_Y$, we have     $\lvert g(b) \rvert \le \lVert g \rVert \cdot \lVert b \rVert \le \lVert g \rVert$, and so 
\begin{equation}\label{Xqs2} g(b) \ge  - \left\| g \right\|,\quad \forall b \in {B_Y}.
\end{equation}
Next, it suffices to prove that
\begin{equation}\label{Xqs3} \frac{1}{\left\| g \right\|}\cdot\delta {B_Y} + E \subseteq P. \end{equation}
For any  $b \in B_Y$ and for any $e \in E$, it follows from $\mathop {\inf }\limits_{e \in E} g(e) \ge \delta $ and (\ref{Xqs2})  that
$$g\left( {\frac{1}{{\left\| g \right\|}}\delta b + e} \right) = g\left( e \right) + {\frac{\delta}{{\left\| g \right\|}}}g(b) \ge g(e) - \delta  \ge 0,$$
which yields ${\frac{1}{{\left\| g \right\|}}\delta b + e} \in P$. This means that (\ref{Xqs3}) is true.
This completes the proof.   \hfill$\Box$

\begin{remark}  In view of  the proof of Theorem \ref{XAQW}, it is easy to obtain that ${E^\# } \ne \emptyset $ if and only if there exist a   convex cone $P$ with $P \ne Y$ and $\delta>0$  such that $\delta {B_Y} + E \subseteq P$, because in the proof of sufficiency, it is not necessary to assume that \(P\) is closed. 
\end{remark}

\begin{remark} \label{RXAQW} By Theorem \ref{XAQW} and Proposition \ref{PwsB}, the following conditions are equivalent to each other: (i) $E^{\#}\neq\varnothing$; (ii) $D(E)>0$; (iii) there exist a convex cone $P\neq Y$ and $\delta>0$ such that $\delta B_Y+E\subseteq P$. Note that the cone $P$ in (iii) is allowed to be neither closed nor pointed, and, by Corollary \ref{CorDeltaEP}, the best possible constant $\delta$ equals $\delta_E(P)=-\sup_{e\in E}\Delta_P(e)$. It is precisely this positive margin $\delta$ that will enable us to establish the existence of $E$-optimal points without any compactness assumption in Section 4.
\end{remark}

Let
\[
\mathcal P_C(E):=
\left\{
P\subseteq Y:
\begin{array}{l}
	P\text{ is a closed convex cone},\ P\neq Y,\\[2mm]
	C\setminus\{0\}\subseteq \operatorname{int}P,\\[2mm]
	E\subseteq P
\end{array}
\right\}.
\]

\begin{theorem} \label{Zwcds} Assume that $E^{\#}\cap C^{\#} \neq\varnothing$.  The following statements are true:
	\begin{itemize}
		\item[(i)]  We have
			\begin{equation}\label{WRE+1}
			\begin{split}
				+\infty > D_C(E) &= \sup_{f \in E^{\#} \cap C^{\#} \cap S_{Y^*}} \inf_{e \in E} f(e) \\
				&= \sup_{f \in E^{\#} \cap S_{Y^*}} \inf_{e \in E} f(e) = D(E) > 0.
			\end{split}
		\end{equation}
		
		\item[(ii)] 	 For each \(f\in E^{\#}\cap C^{\#}\cap S_{Y^*}\), let
		$		P_f:=\{y\in Y:f(y)\ge 0\},	$
		Then,
		\[
		D_C(E)
		=
		\sup_{f\in E^{\#}\cap C^{\#}\cap S_{Y^*}}\delta_E(P_f).
		\]
		\item[(iii)]  We have \(\mathcal P_C(E)\neq\varnothing\) and 	\[
		D_C(E)=\sup_{P\in\mathcal P_C(E)}\delta_E(P).
		\]
		\item[(iv)] For any \(P\in\mathcal P_C(E)\) and any nonzero \(f\in P^*\), one has \(f\in C^{\#}\), and
		\[		\delta_E(P)
		\le
		\frac{\inf_{e\in E}f(e)}{\|f\|}
		\le
		D_C(E).		\]
	\end{itemize}	
\end{theorem}
\emph{Proof}   (i).    It follows from   Remarks  \ref{WEXEQ}   and   \ref{RXEQ}  that  $D_C(E) \le D(E)$ and
\[
0 < D(E)  =   \sup_{\substack{f\in {E^{\#}}\cap S_{Y^*}}}\inf_{e\in E}f(e)   <\infty.
\]
Take an arbitrary \(f\in E^{\#}\cap S_{Y^*}\) and fix \(g_0\in E^{\#}\cap C^{\#}\).
Denote
\[
m_f:=\inf_{e\in E}f(e)>0,\qquad m_{g_0}:=\inf_{e\in E}g_0(e)>0.  
\]
For each \(\lambda\in(0,1)\), set
$
h_\lambda:=(1-\lambda)f+\lambda g_0.
$
By Remark \ref{CRdc}, \(h_\lambda\in E^{\#}\cap C^{\#}\). Therefore
\[
k_\lambda:=\frac{h_\lambda}{\|h_\lambda\|}
\in E^{\#}\cap C^{\#}\cap S_{Y^*}.
\]
Thus
\begin{equation}\label{WRE1}
	D_C(E)\ge \inf_{e\in E}k_\lambda(e)
	=
	\frac{\inf_{e\in E}h_\lambda(e)}{\|h_\lambda\|}.
\end{equation}
By the linear lower bound for the infimum, one has
\begin{equation}\label{WRE2}
	\inf_{e\in E}h_\lambda(e)
	\ge
	(1-\lambda)m_f+\lambda m_{g_0}.
\end{equation}
By the triangle inequality and \(f\in   S_{Y^*}\), we get
\[
0< \|h_\lambda\|
\le
(1-\lambda)\|f\|+\lambda\|g_0\|
=
1+\lambda(\|g_0\|-1).
\]
This together with  (\ref{WRE1})  and  (\ref{WRE2})  implies that 
\[
D_C(E) \ge \frac{\inf_{e\in E}h_\lambda(e)}{\|h_\lambda\|}
\ge
\frac{(1-\lambda)m_f+\lambda m_{g_0}}{1+\lambda(\|g_0\|-1)}.
\]
As \(\lambda\downarrow0\), we obtain $D_C(E)\ge m_f.$
Since \(f\in E^{\#}\cap S_{Y^*}\) is arbitrary, taking the supremum yields
\[
D_C(E)\ge
\sup_{f\in E^{\#}\cap S_{Y^*}}\inf_{e\in E}f(e)
=
D(E).
\]

(ii).  For each \(f\in E^{\#}\cap C^{\#}\cap S_{Y^*}\),    we conclude from  Theorem \ref{Zwdc}(iii)  that \(P_f\) is a closed convex cone, and
\begin{equation}\label{WRE3} \delta_E(P_f)=\inf_{e\in E}f(e). 
\end{equation}
Due to   (\ref{WRE+1})   and (\ref{WRE3}), we get 
\[
D_C(E)  =
\sup_{f\in E^{\#}\cap C^{\#}\cap S_{Y^*}}\inf_{e\in E}f(e)
=
\sup_{f\in E^{\#}\cap C^{\#}\cap S_{Y^*}}\delta_E(P_f).
\]

(iii).  	 
Take an arbitrary $f\in E^{\#}\cap C^{\#}\cap S_{Y^*}.$
It is clear that  \(P_f\) is a closed convex cone and \(P_f\neq Y\). For any \(c\in C\setminus\{0\}\), it follows from \(f\in C^{\#}\) that  $f(c)>0,$
and hence
$ c\in \{y:f(y)>0\}=\operatorname{int}P_f.$
This means that $C\setminus\{0\}\subseteq\operatorname{int}P_f.$
For every \(z\in E\), we have \(f(z)\ge \inf_{e\in E}f(e)>0\), so \(z\in P_f\). Hence
$E\subseteq P_f.$
Therefore, $P_f\in\mathcal P_C(E).$

It follows from  (\ref{WRE3})  that
\[
\sup_{P\in\mathcal P_C(E)}\delta_E(P)
\ge
\delta_E(P_f)
=
\inf_{e\in E}f(e).
\]
Taking the supremum over \(f\in E^{\#}\cap C^{\#}\cap S_{Y^*}\), we obtain
\[
\sup_{P\in\mathcal P_C(E)}\delta_E(P)\ge D_C(E).
\]

Next, we prove that  $$\sup_{P\in\mathcal P_C(E)}\delta_E(P)\le D_C(E) .$$
Take an arbitrary $P\in\mathcal P_C(E).$
If \(\delta_E(P)=0\), then by (i), \(D_C(E)>0\), and immediately
$\delta_E(P)=0<D_C(E).$

In the following, assume that
$ \delta_0:=\delta_E(P)>0.$  Due to  \(C\setminus\{0\}\subseteq\operatorname{int}P\), it is easy  to obtain  \(P^*\setminus\{0\}\subseteq C^{\#}\).
Let $f_0\in P^*\setminus\{0\}$ with \(\|f_0\|=1\).
Then \(f_0\in C^{\#}\).

We show that
\begin{equation}\label{WRE4} 
	\inf_{e\in E}f_0(e)\ge \delta_0 = \delta_E(P).
\end{equation}
Take any \(0\le \delta<\delta_0\). By
$ \delta_0=\sup\{\lambda\ge 0:E+\lambda B_Y\subseteq P\}$,
there exists \(s \ge 0 \) such that \(s>\delta\) and
\[
E+\delta B_Y\subseteq E+sB_Y\subseteq P.
\]
Therefore, for any \(e\in E\) and \(b\in B_Y\), we have $e+\delta b\in P.$
Since \(f_0\in P^*\), it follows that
\[
f_0(e)+\delta f_0(b) = f_0(e+\delta b)\ge 0,
\]
and so
\[
f_0(e)\ge -\delta f_0(b),\qquad \forall b\in B_Y.
\]
Taking the supremum over \(b\in B_Y\) and using
$$ \sup_{b\in B_Y}(-f_0(b))=\|f_0\|=1,$$
we obtain $f_0(e)\ge \delta.$
Since \(e\in E\) is arbitrary, $\inf_{e\in E}f_0(e)\ge \delta.$
Letting \(\delta\uparrow\delta_0\), we obtain that  (\ref{WRE4}) holds.
In particular, it follows from  (\ref{WRE4})  that \(f_0\in E^{\#}\). Then we get $f_0\in E^{\#}\cap C^{\#}\cap S_{Y^*}.$
Therefore,
\[
D_C(E)\ge \inf_{e\in E}f_0(e)\ge \delta_0=\delta_E(P).
\]
Since \(P\in\mathcal P_C(E)\) is arbitrary,
\[
\sup_{P\in\mathcal P_C(E)}\delta_E(P)\le D_C(E).
\]

(iv). Take any \(P\in\mathcal P_C(E)\) and any nonzero \(f\in P^*\).  It follows from  \(P^*\setminus\{0\}\subseteq C^{\#}\) that  \(f\in C^{\#}\). If
$ \delta_E(P)>0,$
we conclude from  (\ref{WRE4})  that
\[
\inf_{e\in E}f(e)\ge \delta_E(P)\|f\|.
\]
That is,
\begin{equation}\label{WRE5}
	\delta_E(P)\le \frac{\inf_{e\in E}f(e)}{\|f\|}.
\end{equation}
If \(\delta_E(P)=0\), then since \(E\subseteq P\) and \(f\in P^*\), we have \(\inf_{e\in E}f(e)\ge 0\), so (\ref{WRE5}) still holds.

On the other hand, if \(\inf_{e\in E}f(e)>0\), then \(f\in E^{\#}\), and hence
\[
\frac{f}{\|f\|}\in E^{\#}\cap C^{\#},\qquad \left\|\frac{f}{\|f\|}\right\|=1.
\]
By the definition of \(D_C(E)\),
\[
\frac{\inf_{e\in E}f(e)}{\|f\|}
=
\inf_{e\in E}\frac{f}{\|f\|}(e)
\le D_C(E).
\]
If \(\inf_{e\in E}f(e)=0\), then it follows from \(D_C(E)>0\) that
\[
0=\frac{\inf_{e\in E}f(e)}{\|f\|}\le D_C(E).
\]
Thus, for every \(P\in\mathcal P_C(E)\) and every nonzero \(f\in P^*\),
\[
\delta_E(P)
\le
\frac{\inf_{e\in E}f(e)}{\|f\|}
\le
D_C(E).
\]
This completes the proof.   \hfill$\Box$

\section{Existence of optimal points}\label{sec4}

\subsection{E-optimal points}

\begin{theorem} \label{DER} Let \(E\) be a \(C\)-improvement set with  $	 D(E)>0$, and let \(A\subseteq Y\) be nonempty. 
	The following statements are true:
	\begin{itemize}
		\item[(i)]		If \(a\in A\) and 	\[
		A\subseteq B(a,D(E)):=\{y\in Y:\|y-a\|<D(E)\},
		\]
		then \(a\in O^E(A)\).  	In particular, if $	\operatorname{diam}(A)<D(E)$, then $O^E(A)=A,$  where  $
		\operatorname{diam}(A):=\sup_{x,y\in A}\|x-y\|. $
		\item[(ii)]  	For every \(\varepsilon\in(0,D(E))\), there exists \(f_\varepsilon\in Y^*\) with \(\|f_\varepsilon\|=1\) such that
		\[
		\alpha_\varepsilon:=\inf_{e\in E}f_\varepsilon(e)>D(E)-\varepsilon>0,
		\]
		and, for any \(a\in A\), if
		$$
		\inf_{x\in A}f_\varepsilon(x)\in\mathbb R
		\quad\text{and}\quad
		f_\varepsilon(a)<\inf_{x\in A}f_\varepsilon(x)+\alpha_\varepsilon,
		$$
		then $	a\in O^E(A).$
	\end{itemize}	
\end{theorem}

\emph{Proof} (i). Take any \(e\in E\). For every \(f\in Y^*\) with \(\|f\|=1\), we have
\[
\inf_{x\in E}f(x)\le f(e)\le \|e\|.
\]
Taking the supremum over \(f\), we obtain
\begin{equation}\label{ZAXB1}
	D(E)=\sup_{\substack{f\in  S_{Y^*}}}\inf_{x\in E}f(x)\le \|e\|,  \qquad
	\forall e\in E.
\end{equation}

Let \(a\in A\) and $ A\subseteq B(a,D(E)).$
Suppose for contradiction that $ a\notin O^E(A).$
Then
$ (a-E)\cap A\ne\varnothing.$
This means that
there exists \(e\in E\)  and   \(a'\in A\) such that
$ a-a'=e $.
By (\ref{ZAXB1}), we have
\begin{equation}\label{ZAXB2}
	\|a-a'\|=\|e\|\ge D(E).
\end{equation}
However, from \(A\subseteq B(a,D(E))\) and \(a'\in A\), we also have
$ \|a-a'\|<D(E), $
which contradicts (\ref{ZAXB2}).  Therefore,
$ a\in O^E(A). $

If \(\operatorname{diam}(A)<D(E)\), then for any \(a\in A\) and any \(a'\in A\), we have
\[
\|a-a'\|<\operatorname{diam}(A)<D(E),
\]
and so $ A\subseteq B(a,D(E)).$
This yields   that \(a\in O^E(A)\). Since \(a\in A\) was arbitrary, it follows that
$ O^E(A)=A.$

(ii).	Fix \(\varepsilon\in(0,D(E))\). By the definition of the supremum, there exists \(f_\varepsilon\in Y^*\) with \(\|f_\varepsilon\|=1\) such that
\[
\alpha_\varepsilon=\inf_{e\in E}f_\varepsilon(e)>D(E)-\varepsilon.
\]

Next, 	we   prove that $	a\in O^E(A),$ that is 
$	(a-E)\cap A=\varnothing.$	Suppose that there exists
$	b\in (a-E)\cap A. $
Then there exists \(e_0 \in E\) such that	$	a-b=e_0.$
By the linearity of \(f_\varepsilon\),
\[
f_\varepsilon(a)-f_\varepsilon(b)=f_\varepsilon(e_0) \ge   \inf_{e\in E}f_\varepsilon(e) =  \alpha_\varepsilon.
\]
Thus,
\[
f_\varepsilon(a)
\ge f_\varepsilon(b)+\alpha_\varepsilon
\ge \inf_{x\in A}f_\varepsilon(x)+\alpha_\varepsilon.
\]
This contradicts the assumption
\[
f_\varepsilon(a)<\inf_{x\in A}f_\varepsilon(x)+\alpha_\varepsilon.
\]
Therefore,   \(a\in O^E(A)\).
This completes the proof.   \hfill$\Box$

\begin{remark} \label{RDER} Theorem \ref{DER} imposes neither compactness nor convexity on \(A\): it only requires that \(A\) is ``small'' when compared with the dual margin \(D(E)\), in the sense that \(\operatorname{diam}(A)<D(E)\). If \(A\) is unbounded, Theorem \ref{DER} cannot be applied directly. However, the chain argument developed below (Theorems \ref{QWS} and \ref{DSQe}) still yields $E$-optimal points under a purely order-boundedness condition on $A$, with no compactness assumption.
\end{remark}

\begin{definition} \label{defchain} Let \(A\subseteq Y\) and \(a_0\in A\). A finite sequence \(a_0,a_1,\dots,a_n\in A\) \((n\ge0)\) is called an  \(E\)-improvement chain starting from \(a_0\), if
	\[
	a_{i-1}-a_i\in E
	\]
	for every \(i=1,\dots,n\), the integer \(n\) is called the  chain length (with \(n=0\) corresponding to the empty chain). If there exists a sequence \(a_0,a_1,a_2,\dots\) in \(A\) satisfying
	\[
	a_{i-1}-a_i\in E,  \qquad \forall  i  \in \mathbb{N},
	\]
	then it is called an  infinite \(E\)-improvement chain.
\end{definition}

\begin{theorem} \label{QWS}    Let  \(P\subseteq Y\) be a convex cone  with \(P\neq Y\). Assume that there exists \(\delta>0\) such that  $\delta B_Y+E\subseteq P$, \(A\subseteq Y\) is nonempty, and $\bar\beta:=\sup_{a\in A}\Delta_P(a)<+\infty.$  Then:
	\begin{itemize}
		\item[(i)] For any \(a_0  \in A \), every \(E\)-improvement chain	$		a_0,a_1,\dots,a_n	$
		starting from \(a_0\) satisfies
		\[
		\Delta_P(a_i)\ge \Delta_P(a_0)+i \lambda,\qquad i=0,1,\dots,n,
		\]
		and
		\[
		n\le \frac{\bar\beta-\Delta_P(a_0)}{\lambda}
		\le \frac{\bar\beta+\|a_0\|}{\lambda},
		\]
		where  $\lambda = \delta_E(P) >0 $.	In particular, there is no infinite \(E\)-improvement chain starting from \(a_0\).
		\item[(ii)] For any \(a_0  \in A \),  there exist \(m \in\mathbb N\) and
		$	a_1,\dots,a_m\in A$
		such that  $a_m\in O^E(A)$ and
		\[
		a_{i-1}-a_i\in E,\qquad i=1,\dots,m.
		\]
	\end{itemize}
\end{theorem}
\emph{Proof}  (i).  By  $\delta B_Y+E\subseteq P$  and Corollary   \ref{CorDeltaEP}, we have
\begin{equation}\label{SDXB1}
	0 < \delta \le \lambda = \delta_E(P) =-	\sup_{e\in E}\Delta_P(e).
\end{equation}
Let	$	a_0,a_1,\dots,a_n $
be any \(E\)-improvement chain starting from \(a_0\), i.e.,
\[
a_{i-1}-a_i\in E,\qquad i=1,\dots,n.
\]
This together with  (\ref{SDXB1})  implies that 
$$		\Delta_P(a_{i-1}-a_i)\le   \sup_{e\in E}\Delta_P(e) =    -\lambda, \qquad i=1,\dots,n. $$
Combining this with Remark  \ref{SQBY}, we have
\begin{equation} \label{SDXB2}
	\Delta_P(a_0-a_n)
	=\Delta_P\left(\sum_{i=1}^n (a_{i-1}-a_i)\right) 
	\le \sum_{i=1}^n \Delta_P(a_{i-1}-a_i)
	\le -n \lambda. 
\end{equation}
Using the subadditivity of \(\Delta_P\) (Remark  \ref{SQBY}) again,
\[
\Delta_P(a_0)
=\Delta_P\bigl((a_0-a_n)+a_n\bigr)
\le \Delta_P(a_0-a_n)+\Delta_P(a_n).
\]
This together with  (\ref{SDXB2})  implies that
\begin{equation} \label{SDXB3}
	\Delta_P(a_n)
	\ge \Delta_P(a_0)+n  \lambda. 
\end{equation}

For every \(i\in\{0,1,\dots,n\}\), the prefix
$	a_0,a_1,\dots,a_i $
is still an \(E\)-improvement chain. Applying (\ref{SDXB3})  to this prefix gives
$$
\Delta_P(a_i)\ge \Delta_P(a_0)+ i \lambda,
\qquad i=0,1,\dots,n.  
$$

Since \(a_n\in A\),   we have
$	\Delta_P(a_n)\le  \sup_{a\in A}\Delta_P(a) = \bar\beta.$
Combining this with (\ref{SDXB3}),
\[
\Delta_P(a_0)+n   \lambda \le \Delta_P(a_n)\le \bar\beta,
\]
and so 
\begin{equation} \label{SDXB4}		n\le \frac{\bar\beta-\Delta_P(a_0)}{\lambda}.    
\end{equation}
Since \(\Delta_P(0)=0\) and   \(\Delta_P\) is \(1\)-Lipschitz, we have 
\[
\lvert \Delta_P(a_0) \rvert
= \lvert \Delta_P(a_0) - \Delta_P(0) \rvert
\le \lVert a_0 - 0 \rVert
= \lVert a_0 \rVert,
\]
and so
$	\Delta_P(a_0)\ge -\|a_0\|.$
This together with  (\ref{SDXB4})  implies that 
\begin{equation} \label{SDXB5}	
	n\le \frac{\bar\beta-\Delta_P(a_0)}{\lambda}
	\le \frac{\bar\beta+\|a_0\|}{\lambda}.  
\end{equation}
By (\ref{SDXB5}), it is easy to see that there is no infinite \(E\)-improvement chain starting from \(a_0\).

(ii). 	 Let
\[
\eta:=\frac{\bar\beta-\Delta_P(a_0)}{\lambda},
\]
and let 
$	n_0:=\lfloor \eta \rfloor\in\mathbb N.$
Now we prove that there exist	$	n\in\{0,1,\dots,n_0\}$
and \(a_1,\dots,a_n\in A\) such that  $	a_n\in O^E(A)$ and
\[
a_{i-1}-a_i\in E,\qquad i=1,\dots,n.
\]

Greedy construction:	start from \(a_0\).

If \(a_0\in O^E(A)\), take \(n=0\). The empty chain suffices, and the assertion holds.

If \(a_0\notin O^E(A)\), then  $	(a_0-E)\cap A\neq\varnothing.$  This means that there exists \(a_1 \in A\)  such that	$	a_0-a_1\in E.$

If \(a_1\in O^E(A)\), stop; otherwise continue.

In general, if $	a_0,a_1,\dots,a_k\in A$
have been constructed and \(a_k\notin O^E(A)\), then
$	(a_k-E)\cap A\neq\varnothing.$
Choose $	a_{k+1}\in (a_k-E)\cap A  $
so that $	a_k-a_{k+1}\in E.$

Suppose, to the contrary, that the greedy process does not terminate within the first \(n_0\) steps, i.e., one can construct
$	a_0,a_1,\dots,a_{n_0}$	with
\[
a_k\notin O^E(A),\qquad k=0,1,\dots,n_0.
\]
Then for \(k=n_0\), one can still choose
$	a_{n_0+1}\in (a_{n_0}-E)\cap A,$
obtaining an \(E\)-improvement chain of length \(n_0+1\):
\[
a_0,a_1,\dots,a_{n_0+1}.
\]
It follows from  (\ref{SDXB4})  that
\begin{equation}\label{SDXB6}	
	n_0+1\le 	 \frac{\bar\beta-\Delta_P(a_0)}{\lambda} =\eta.
\end{equation}
But $	n_0+1=\lfloor  \eta \rfloor+1> \eta,$
which contradicts (\ref{SDXB6}). 
Therefore, the greedy process must terminate at some $	n\in\{0,1,\dots,n_0\} $
and yield   $	a_n\in O^E(A).$
This completes the proof.   \hfill$\Box$

\begin{theorem} \label{DSQe}  Assume that  there exist a convex cone $P$ with $P \ne Y$ and $\delta>0$  such that $\delta {B_Y} + E \subseteq P$.	If  $A$ is $P$-bounded, then  for every \(a\in A\), there exists \(a^*\in O^E(A)\) such that $	a-a^*\in P.$
	In particular, \(O^E(A)\neq\varnothing\).
\end{theorem}
\emph{Proof}  It follows from   Remark   \ref{AQWD}    that  $A$ is $P$-bounded if and only if  $\sup_{a\in A}\Delta_P(a)<+\infty.$  For any \(a_0 \in A\),  by  Theorem  \ref{QWS} (ii),  there exist \(m \in\mathbb N\) and
$	a_1,\dots,a_m\in A$
such that  $a_m\in O^E(A)$ and
\[
a_{i-1}-a_i\in E,\qquad i=1,\dots,m.
\]
Since  $ E \subseteq P$ and $P$ is a convex cone, we get 
$$  a_0 - a_m =    \sum_{i=1}^m (a_{i-1}-a_i) \in P. $$
This completes the proof.   \hfill$\Box$

For $f \in E^ \#$, let $P_f = \left\{ {y \in Y:f(y) \ge 0} \right\}$. It is clear that $P_f$ is a closed convex cone.  By  Theorems  \ref{XAQW}  and  \ref{DSQe}, we get the following  corollary. 

\begin{corollary} \label{CorDSQe}   Let $f \in E^ \#$.  If  $A$ is $P_f$-bounded, then  for every \(a\in A\), there exists \(a^*\in O^E(A)\) such that $	a-a^*\in P_f.$
	In particular, \(O^E(A)\neq\varnothing\).
\end{corollary}

\begin{remark} \label{RQWS} Theorems \ref{QWS} and \ref{DSQe} and Corollary \ref{CorDSQe} require only the order-boundedness of $A$ (namely, $P$-boundedness, or equivalently the finiteness of $\bar\beta_P(A)$ by Remark \ref{AQWD}); no compactness, closedness or convexity of $A$ is assumed. The mechanism behind the proofs is the following: along any $E$-improvement chain $a_0,a_1,\dots$, the quantity $\Delta_P(a_i)$ increases by at least $\lambda=\delta_E(P)>0$ at each step, while it is bounded above by $\bar\beta_P(A)<+\infty$.  Hence every such chain must terminate after at most $(\bar\beta_P(A)+\|a_0\|)/\lambda$ steps, and the last point of a maximal chain is $E$-optimal. This also provides a constructive, greedy way to locate $E$-optimal points.
\end{remark}

\begin{definition} \label{defQ} Let \(f\in E^{\#}\), and set
	\[
	m_f=\inf_{e\in E} f(e)>0.
	\]
	For $ \alpha >0 $, define
	\[
	Q(f,\alpha)=\{a\in A: f(a)\le f(x)+\alpha,\ \forall x\in A\}.
	\]
\end{definition}

Motivated by Theorem 5.3 in \cite{GJN2012}, we present the following theorem.
\begin{theorem}   \label{TTDFxl}     Suppose that  \(f\in E^{\#}\) and
	$0 < \alpha<m_f$.  
	Then $	Q(f,\alpha)\subseteq O^E(A).$
	Furthermore, if
	$	\inf_{a\in A} f(a)>-\infty, $
	then $	Q(f,\alpha)\neq\emptyset, $	and hence $	O^E(A)\neq\emptyset.$
\end{theorem}

\emph{Proof}	Take any \(a\in Q(f,\alpha)\). Then \(a\in A\), and
\begin{equation}\label{ZAqB1}
	f(a)\le f(x)+\alpha,\qquad \forall x\in A.  
\end{equation}
To prove that \(a\in O^E(A)\), it suffices to show that
$	(a-E)\cap A=\varnothing.$
Suppose, for contradiction, that this is not true. Then there exist \(x\in A\)  and \(e_0 \in E\)   such that
$	x=a- e_0,$
equivalently,  $e_0 =a-x.$
Since \(f\) is a linear functional,   we obtain
$	f(e_0)=f(a-x)=f(a)-f(x).  $
This together with  (\ref{ZAqB1})  implies that 
\begin{equation}\label{ZAqB2}
	f(e_0) = 	f(a)-f(x)\le \alpha.  
\end{equation}
However,  it follows from   \(e_0\in E\)  and  \(0<\alpha<m_f\) that    
\[
f(e_0) \ge 	 \inf_{e\in E}f(e) = m_f > \alpha >0,
\]
which contradicts (\ref{ZAqB2}).  Thus, $a\in O^E(A)$, and so $Q(f,\alpha)\subseteq O^E(A).$

Let
\[
\eta:=\inf_{a\in A}f(a)>-\infty.
\]
This means that $	\eta \in\mathbb R.$
For \(\alpha>0\),  there exists \(a_0\in A\) such that $f(a_0)<	\eta+\alpha.$  Then, for every \(x\in A\), we have 
$ f(a_0)<\eta +\alpha\le f(x)+\alpha.$
This shows that $	a_0\in Q(f,\alpha)$ and so $Q(f,\alpha)\neq\varnothing$.
Combining this with  $Q(f,\alpha)\subseteq O^E(A)$,
we immediately obtain $O^E(A)\neq\varnothing.$
This completes the proof.   \hfill$\Box$

\begin{example} \label{ex1} Let $Y=\mathbb R^2$ be endowed with the Euclidean norm, let $C=\mathbb R_+^2$, and let
	\[
	E=(1,0)+\mathbb R_+^2=\{x=(x_1,x_2)\in\mathbb R^2:x_1\ge1,\ x_2\ge0\}.
	\]
	Then $E$ is a closed convex $C$-improvement set with $d(0,E)=1$, so by Theorem \ref{Zwdc}(i) one has $D(E)=1$. Let
	\[
	A=\{(t,t)\in\mathbb R^2:t\ge0\},
	\]
	which is a closed, unbounded (hence noncompact) ray. We claim that
	\[
	O^E(A)=\{(t,t):0\le t<1\}.
	\]
	Indeed, for $a=(t,t)$ and $e=(e_1,e_2)\in E$, one has $a-e=(t-e_1,t-e_2)\in A$ if and only if $t-e_1=t-e_2\ge0$, that is, $e_1=e_2\ge1$ and $t\ge e_1$; such an $e$ exists if and only if $t\ge1$. Hence $a\notin O^E(A)$ exactly when $t\ge1$, and the claim follows. In particular, $O^E(A)\neq\emptyset$ although $A$ is neither compact nor bounded.
	
	Take $f=(1,0)\in\mathbb R^2$. Then $f\in E^\#$ with $m_f=\inf_{e\in E}f(e)=1$, and $P_f=\{x\in\mathbb R^2:x_1\ge0\}$. Since $A\subseteq P_f$, the set $A$ is $P_f$-bounded, and Corollary \ref{CorDSQe} yields, for every $a\in A$, an $a^*\in O^E(A)$ with $a-a^*\in P_f$. For instance, for $a_0=(2,2)$ the greedy construction of Theorem \ref{QWS}(ii) produces the $E$-improvement chain
	\[
	(2,2),\ (1,1),\ (0,0),
	\]
	because $(2,2)-(1,1)=(1,1)\in E$, $(1,1)-(0,0)=(1,1)\in E$, and $(0,0)\in O^E(A)$. Here $\delta_E(P_f)=\inf_{e\in E}f(e)/\|f\|=1$ by Theorem \ref{Zwdc}(iii), and $\bar\beta:=\sup_{a\in A}\Delta_{P_f}(a)=0$ since $\Delta_{P_f}((t,t))=-t$; the chain-length bound of Theorem \ref{QWS}(i) reads $n\le(\bar\beta-\Delta_{P_f}((2,2)))/\delta_E(P_f)=2$, which is attained by the above chain.
	
	Moreover, $\inf_{a\in A}f(a)=0>-\infty$, so Theorem \ref{TTDFxl} shows that for every $0<\alpha<1$,
	\[
	Q(f,\alpha)=\{(t,t):0\le t\le\alpha\}\neq\emptyset
	\quad\text{and}\quad
	Q(f,\alpha)\subseteq O^E(A).
	\]
	Note also that if one takes instead $A'=\{x\in\mathbb R^2:\|x\|\le1/4\}$, then $\operatorname{diam}(A')=1/2<1=D(E)$, and Theorem \ref{DER} gives $O^E(A')=A'$.
\end{example}

\subsection{E-Henig proper optimal points}

\begin{theorem} \label{HenigQ} Assume that \(	f\in E^{\#}\cap C^{\#}\) and
	$0 < \alpha \le  m_f$. 
	Then \(Q(f,\alpha)\subseteq O_H^E(A)\).
	Furthermore, if
	$	\inf_{a\in A} f(a)>-\infty,$
	then $	Q(f,\alpha)\neq\emptyset, $	and hence $	O_H^E(A) \neq\emptyset.$
\end{theorem}

\emph{Proof}
Since \(f\in C^{\#}\), we have \(f\neq0\), and  $f(c)>0$ for any $c\in C\setminus\{0\}$.
Define
\[
B:=\{c\in C:f(c)=1\}.
\]
It is clear that \(B\) is convex and \(0\notin \operatorname{cl}B\).
Choose
\begin{equation}\label{QAB1}
	0<\delta<\frac1{\|f\|}.
\end{equation}
Define
\[
D:=B+\delta B_Y,
\qquad
C_f:=\operatorname{cone}(D)=\{t d:t\ge0,\ d\in D\}.
\]
It is easy to see that \(C_f\) is a pointed convex cone.

Next we prove that
\[
C\setminus\{0\}\subseteq\operatorname{int}C_f.
\]
Take any \(c\in C\setminus\{0\}\). Since \(f(c)>0\), we have
\[
b:=\frac{c}{f(c)}\in B.
\]
For any \(v\in B_Y\),  we get
$	b+\delta v\in B+\delta B_Y=D\subseteq C_f. $
Thus
\[
c+\delta f(c)v
=f(c)\left(\frac{c}{f(c)}+\delta v\right)
=f(c)(b+\delta v)\in C_f.
\]
This means that
$	c+\delta f(c)B_Y\subseteq C_f.$
Since \(\delta f(c)>0\), this shows that \(c\) is an interior point of \(C_f\). By the arbitrariness of \(c\in C\setminus\{0\}\),  we have 
$	C\setminus\{0\}\subseteq\operatorname{int}C_f.$

For any \(y\in C_f\setminus\{0\}\), there exist \(t_0>0\) and \(d_0\in D\) such that \(y=t_0 d_0\). Since \(d_0\in D=B+\delta B_Y\), there exist \(b_0\in B\) and \(z_0\in B_Y\) such that \(d_0=b_0+\delta z_0\). This together with    (\ref{QAB1}) implies that 
\[
f(d_0)=f(b_0)+\delta f(z_0)\ge 1-\delta\|f\|>0,
\]
and so
$ 	f(y)=t_0 f(d_0)>0. $
Therefore
\begin{equation}\label{QAB2}
	f(y)>0,\qquad \forall y\in C_f\setminus\{0\}.
\end{equation}

Take any \(a\in Q(f,\alpha)\). We prove that
\begin{equation}\label{QAB3}
	(A+E-a)\cap\bigl(-C_f\setminus\{0\}\bigr)=\varnothing.
\end{equation}

Suppose, on the contrary, that there exists
$	z\in (A+E-a)\cap\bigl(-C_f\setminus\{0\}\bigr).$
Then there exist \(x\in A\) and \(e\in E\) such that
$	z=x+e-a $	and \(-z\in C_f\setminus\{0\}\).
It follows from  (\ref{QAB2})  that
\begin{equation}\label{QAB4}
	f(z)<0. 	 
\end{equation}

On the other hand, since \(a\in Q(f,\alpha)\) and \(x\in A\), we have
\begin{equation}\label{QAB5}
	f(x) - f(a)  \ge -\alpha.
\end{equation}
Also, since \(e\in E\) and \(m_f=\inf_{e\in E}f(e)\), we have
$	f(e)\ge m_f. $	Combining this with  (\ref{QAB5}), we get
\[	f(z)	 =f(x)+f(e)-f(a) 
\ge m_f-\alpha   \ge  0,	\]
which contradicts (\ref{QAB4}).   	Therefore, (\ref{QAB3}) holds. (\ref{QAB3})   implies \(a\in O_H^E(A)\). Since \(a\in Q(f,\alpha)\) was arbitrary,
$ 	Q(f,\alpha)\subseteq O_H^E(A).$

Similar to the proof of Theorem  \ref{TTDFxl}, we  obtain that if
$	\inf_{a\in A} f(a)>-\infty,$
then $	Q(f,\alpha)\neq\emptyset, $	and so $	O_H^E(A) \neq\emptyset.$
This completes the proof.   \hfill$\Box$

\begin{remark} \label{RHenig} In Theorem \ref{HenigQ}, the functional $f\in E^{\#}\cap C^{\#}$ plays a double role: it scalarizes the problem through the set $Q(f,\alpha)$, and it generates the dilating cone $C_f=\operatorname{cone}(B+\delta B_Y)$, where $B=\{c\in C:f(c)=1\}$, which is used to verify the Henig properness of the points of $Q(f,\alpha)$. The assumption $\inf_{a\in A}f(a)>-\infty$ is a scalar boundedness condition on $A$, which is much weaker than compactness.
\end{remark}

\begin{theorem} \label{OHEP} Let \(P\subseteq Y\) be a closed convex pointed cone satisfying $	C\setminus\{0\}\subseteq \operatorname{int}P.$   Assume that there exists $\delta>0$  such that 	$\delta B_Y+E\subseteq P$
	and  $A$ is $P$-bounded. Then  $	O_H^E(A)\neq\varnothing.$
\end{theorem}

\emph{Proof}  By  $\delta B_Y+E\subseteq P$ and Lemma  \ref{YLLQW}, we have 
\begin{equation}\label{CRE1}   
	\sup_{e\in E}\Delta_P(e)\le-\delta.
\end{equation}
Since $A$ is $P$-bounded,  there exists $\beta >0$  such that \(A\subseteq \beta B_Y+P\).  By Lemma  \ref{dA-BY}(ii),  it is easy to see that 
\begin{equation}\label{CRE2}   
	\sup_{a\in A}\Delta_P(a)\le\beta.
\end{equation}

We now prove that there exists \(a^*\in A\) such that
\begin{equation} \label{CRE3}   
	(A+E-a^*)\cap(-P\setminus\{0\})=\varnothing.
\end{equation}
If not, then for every \(a\in A\),
\begin{equation} \label{CRE4}   
	(A+E-a)\cap(-P\setminus\{0\})\neq\varnothing.
\end{equation}
Choose any \(a_1\in A\). By  (\ref{CRE4}), there exist \(a_2\in A\), \(e_1\in E\), and \(z_1\in P\setminus\{0\}\) such that
$	a_2+e_1-a_1=-z_1.$
Equivalently,
\begin{equation} \label{CRE5}   
	a_1-a_2=e_1+z_1.
\end{equation}
By (\ref{CRE1}), \(\Delta_P(e_1)\le-\delta\). Also, since \(z_1\in P\), we have \(	\Delta_P(z_1)  \le  0\).
By  (\ref{CRE5}) and  Remark  \ref{SQBY},  we get
\begin{equation} \label{CRE6}   
	\Delta_P(a_1-a_2)
	=\Delta_P(e_1+z_1)
	\le \Delta_P(e_1)+\Delta_P(z_1)
	\le -\delta.
\end{equation}
Using Remark  \ref{SQBY} again,
\[
\Delta_P(a_1)
=\Delta_P\bigl(a_2+(a_1-a_2)\bigr)
\le \Delta_P(a_2)+\Delta_P(a_1-a_2).
\]
Combining this with  (\ref{CRE6}), we obtain
$	\Delta_P(a_1)\le \Delta_P(a_2)-\delta,$
that is,
$$		\Delta_P(a_2)\ge \Delta_P(a_1)+\delta. $$

Repeating the above argument for \(a_2\in A\), by  (\ref{CRE4}) there exist \(a_3\in A\), \(e_2\in E\), and \(z_2\in P\setminus\{0\}\) such that
$	a_2-a_3=e_2+z_2.$ 	Similarly, we obtain
\[
\Delta_P(a_3)\ge \Delta_P(a_2)+\delta.
\]
Proceeding recursively, we obtain a sequence \(\{a_n\}_{n=1}^{\infty}\subseteq A\) satisfying
$$
\Delta_P(a_{n+1})\ge \Delta_P(a_n)+\delta,
\qquad \forall n \in \mathbb{N}.
$$
Thus, we obtain 
\begin{equation} \label{CRE7}   
	\Delta_P(a_{n+1})\ge \Delta_P(a_1)+ n  \delta,
	\qquad \forall n \in \mathbb{N}.
\end{equation}
It follows from   (\ref{CRE2})  that
\begin{equation}  \label{CRE8} 
	\Delta_P(a_{n+1})\le\beta, 	\qquad \forall n \in \mathbb{N}. 	 
\end{equation}
However, by (\ref{CRE7}), when
\[
n> \frac{\beta-\Delta_P(a_1)}{\delta},
\]
we have $$	\Delta_P(a_{n+1})
\ge \Delta_P(a_1)+ n  \delta
>\beta, $$
which contradicts  (\ref{CRE8}).
Therefore   there exists \(a^*\in A\) satisfying (\ref{CRE3}). Thus \(a^*\in O_H^E(A)\). This completes the proof.   \hfill$\Box$

\begin{example} \label{ex2} Let $Y=\mathbb R^2$ with the Euclidean norm, $C=\mathbb R_+^2$, $E=(1,0)+\mathbb R_+^2$, and let $f=(1,1)\in Y^*$ be defined by $f(x)=x_1+x_2$. Then $f\in E^{\#}\cap C^{\#}$ and $m_f=\inf_{e\in E}f(e)=1$. Consider the unbounded (hence noncompact) wedge
	\[
	A=\{x=(x_1,x_2)\in\mathbb R^2:x_1\ge x_2\ge0\}.
	\]
	Since $\inf_{a\in A}f(a)=0>-\infty$, Theorem \ref{HenigQ} implies that for every $0<\alpha\le1$,
	\[
	Q(f,\alpha)=\{a\in A:f(a)\le\alpha\}\neq\emptyset
	\quad\text{and}\quad
	Q(f,\alpha)\subseteq O_H^E(A),
	\]
	so that $O_H^E(A)\neq\emptyset$. For instance, $a_0=(0,0)\in Q(f,1)\subseteq O_H^E(A)$. This can also be verified directly: $A+E\subseteq\{x\in\mathbb R^2:f(x)\ge1\}$, while the cone $C_1:=\{x\in\mathbb R^2:f(x)>0\}\cup\{0\}$ is convex and pointed with $C\setminus\{0\}\subseteq\operatorname{int}C_1$ and $-C_1\setminus\{0\}\subseteq\{x:f(x)<0\}$; hence $(A+E-a_0)\cap(-C_1\setminus\{0\})=\emptyset$.
	
	Next, put
	\[
	P=\left\{x\in\mathbb R^2:x_1+\tfrac12 x_2\ge0,\ x_2+\tfrac12x_1\ge0\right\}.
	\]
	Then $P$ is a closed convex pointed cone with $C\setminus\{0\}\subseteq\operatorname{int}P$. Moreover, $\tfrac12 B_Y+E\subseteq P$: indeed, for $e\in E$ and $b\in B_Y$ one has
	\[
	\left(e_1+\tfrac12 b_1\right)+\tfrac12\left(e_2+\tfrac12 b_2\right)
	\ge 1-\tfrac12\left\|(1,\tfrac12)\right\|=1-\tfrac{\sqrt5}{4}>0,
	\]
	and, similarly, $\left(e_2+\tfrac12 b_2\right)+\tfrac12\left(e_1+\tfrac12 b_1\right)\ge\tfrac12-\tfrac{\sqrt5}{4}>0$. Since $A\subseteq P$, the set $A$ is $P$-bounded, and Theorem \ref{OHEP} yields $O_H^E(A)\neq\emptyset$, again without any compactness assumption.
\end{example}

\subsection{E-strictly optimal points}

\begin{theorem} \label{BstEsharp} Let  $B$ be a base of $C$. Then  $B^{st} \cap {E^\# } \ne \emptyset $ if and only if there exist a closed convex cone $P$ with $P \ne Y$ and $\delta>0$  such that $\delta {B_Y} + E \subseteq P$, and there exists $\beta>0$  such that $\beta {B_Y} + B \subseteq P$. 
\end{theorem}
\emph{Proof} $ \Leftarrow $.  Since $E\neq\varnothing$, $B\neq\varnothing$ and $\delta B_Y+E\subseteq P$, $\beta B_Y+B\subseteq P$, we have $\operatorname{int}P\neq\varnothing$. Similar to the proof of Theorem   \ref{XAQW}, by the separation theorem for convex sets there exists $0 \ne f \in {Y^*}$ such that $f(y) \ge f\left( 0 \right) = 0$ for any $y \in P$.
Due to $f \neq 0$, taking $\rho:=\min\{\delta,\beta\}>0$, there exists  $y_0 \in \rho B_Y \subseteq \delta B_Y \cap \beta B_Y$ such that $f\left(y_0\right)<0$. 
In view of the proof of Theorem   \ref{XAQW}, we obtain 
$\mathop {\inf }\limits_{e \in E} f(e) \ge  - f\left( {{y_0}} \right) > 0$ and $\mathop {\inf }\limits_{b \in B} f(b) \ge  - f\left( {{y_0}} \right) > 0$, which yields $f \in B^{st} \cap {E^\# }$.

$ \Rightarrow $. Let $g \in B^{st} \cap {E^\# }$. It follows from  $g \in   {E^\# }$  that there exists $\delta>0$  such that $\mathop {\inf }\limits_{e \in E} g(e) \ge \delta $. Due to $g \in B^{st}$, there exists $\beta>0$  such that $\mathop {\inf }\limits_{b \in B} g(b) \ge \beta $.  Let $P = \left\{ {y \in Y:g(y) \ge 0} \right\}$. Similar to the proof of Theorem   \ref{XAQW}, we can get $\frac{1}{\|g\|} \delta B_Y+E \subseteq P$.
By the similar arguments, we have $\frac{1}{\|g\|} \beta B_Y+B \subseteq P$. This completes the proof.   \hfill$\Box$

\begin{theorem} \label{OFE} Let  $B$ be a base of $C$, and let \(A\subseteq Y\) be nonempty. Assume that  there exist a convex cone $P$ with $P \ne Y$ and $\delta>0$  such that $\delta {B_Y} + E \subseteq P$, and there exists $\beta>0$  such that $\beta {B_Y} + B \subseteq P$.
	If  $A$ is $P$-bounded, then $O_{FE}^E(A,B) \ne \emptyset $.	
\end{theorem}
\emph{Proof} It follows from  $\delta {B_Y} + E \subseteq P$  that $\delta {B_Y}  -E \subseteq -P$. This together with  Lemma \ref{YLLQW}  implies that
\begin{equation}\label{AQDB1} \mathop {\sup }\limits_{x \in  - E} {\Delta _{ - P}}(x) \le  - \delta .
\end{equation}
Noting that   $A$ is $P$-bounded, there exists  $\lambda>0$ such that
\begin{equation}\label{AQDB2} A \subseteq \lambda {B_Y} + P.
\end{equation}
For any $a \in A$,  by  (\ref{AQDB2}),    there exist  ${b_0} \in {B_Y}$ and $p_0 \in P$
such that $a= \lambda b_0+p_0$. Due to Proposition  \ref{DTxzz}(iii) (the monotonicity and the positive homogeneity of $\Delta_{-P}$), we have 
\begin{equation}\label{AQDB3} \Delta_{ - P}(a)=\Delta_{ - P}\left(\lambda b_0+p_0\right)  \ge 
	\Delta_{ - P}\left(\lambda b_0\right)=\lambda \Delta_{ - P} \left(b_0\right).
\end{equation}
Since  ${\Delta _P}$ is 1-Lipschitzian and $\Delta_P(0)=0$, we get
$$\lvert \Delta_{-P}(b_0) \rvert = \lvert \Delta_{-P}(b_0) - \Delta_{-P}(0) \rvert \le \lVert b_0 \rVert \le 1,$$ and so $\Delta_{-P}(b_0) \ge -1$.
Combining this with  (\ref{AQDB3}),   we have $${\Delta _{ - P}}(a) \ge \lambda {\Delta _{ - P}}\left( {{b_0}} \right) \ge  - \lambda .$$  By the arbitrariness of $a \in A$, we obtain 
\begin{equation}\label{AQDB4} \mathop {\inf }\limits_{a \in A} {\Delta _{ - P}}(a) \ge  - \lambda .
\end{equation}
Next, we prove that $O_{FE}^E(A,B) \ne \emptyset $. In fact, if $O_{FE}^E(A,B) = \emptyset $, then for any $a \in A$, we have $a \notin O_{FE}^E(A,B)$. Let $\beta_0=\frac{1}{2} \beta$. For $\beta_0 B_Y \in N(0)$,   it follows from  Remark \ref{DEFAB}   that 
\begin{equation}\label{AQDB5} {\rm{cone}}(A + E - a) \cap \left( {{\beta _0}{B_Y} - B} \right) \ne \emptyset  .
\end{equation}
Noting that ${\beta _0}{B_Y} - B + {\beta _0}{B_Y} = \beta {B_Y} - B \subseteq  - P$, we have 
\begin{equation}\label{AQDB6} {\beta _0}{B_Y} - B \subseteq  - {\mathop{\rm int}} P.
\end{equation}
Due to $P \ne Y$, we have $0 \notin  - {\mathop{\rm int}} P$. This together with   (\ref{AQDB6})  implies that   $0 \notin {\beta _0}{B_Y} - B$. Combining this with (\ref{AQDB5}), we obtain
\begin{equation}\label{AQDB7} (A + E - a) \cap {\rm{con}}{{\rm{e}}^0}\left( {{\beta _0}{B_Y} - B} \right) \ne \emptyset .
\end{equation}
Let $a_1 \in A$. It follows from  (\ref{AQDB7})  that $a_2+e_1-a_1=\varphi_1\left(\beta_0 b_1-z_1\right)$, where  $a_2 \in A$,  $e_1 \in E$, $\varphi_1>0$, $b_1 \in B_Y$ and  $z_1 \in B$. By  (\ref{AQDB6}), we have  $\Delta_{-P}\left(\beta_0 b_1-z_1\right)<0$. This together with Proposition  \ref{DTxzz}(iii) (the positive homogeneity) yields  that
$${\Delta _{ - P}}\left( {{a_2} + {e_1} - {a_1}} \right) = {\Delta _{ - P}}\left( {{\varphi _1}\left( {{\beta _0}{b_1} - {z_1}} \right)} \right) = {\varphi _1}{\Delta _{ - P}}\left( {{\beta _0}{b_1} - {z_1}} \right) < 0.$$
Then, we conclude from    (\ref{AQDB1}) and Remark \ref{SQBY}  that
$${\Delta _{ - P}}\left( {{a_2} - {a_1}} \right) \le {\Delta _{ - P}}\left( {{a_2} + {e_1} - {a_1}} \right) + {\Delta _{ - P}}\left( { - {e_1}} \right) < {\Delta _{ - P}}\left( { - {e_1}} \right) \le  - \delta .$$
For $a_2 \in A$, due to (\ref{AQDB7}), we have $a_3+e_2-a_2=\varphi_2\left(\beta_0 b_2-z_2\right)$, where  $a_3 \in A$,  $e_2 \in E$, $\varphi_2>0$, $b_2 \in B_Y$ and  $z_2 \in B$.  It follows from  (\ref{AQDB6}) and Proposition  \ref{DTxzz}(iii) that
$$ {\Delta _{ - P}}\left( {{a_3} + {e_2} - {a_2}} \right) =  {\Delta _{ - P}}\left( {{\varphi _2}\left( {{\beta _0}{b_2} - {z_2}} \right)} \right) = {\varphi _2}{\Delta _{ - P}}\left( {{\beta _0}{b_2} - {z_2}} \right) < 0.$$
Combining this with  (\ref{AQDB1}) and Remark \ref{SQBY}, we obtain
$${\Delta _{ - P}}\left( {{a_3} - {a_2}} \right) \le {\Delta _{ - P}}\left( {{a_3} + {e_2} - {a_2}} \right) + {\Delta _{ - P}}\left( { - {e_2}} \right) < {\Delta _{ - P}}\left( { - {e_2}} \right) \le  - \delta .$$
By that analogy, for $a_n \in A$, there exists $a_{n+1} \in A$  such that ${\Delta _{ - P}}\left( {{a_{n + 1}} - {a_n}} \right) \le  - \delta $. Then by Remark \ref{SQBY}, we get
\begin{equation}\label{AQDB8} {\Delta _{ - P}}\left( {{a_{n + 1}} - {a_1}} \right) = {\Delta _{ - P}}\left( {\sum\limits_{i = 1}^n  {\left( {{a_{i + 1}} - {a_i}} \right)} } \right) \le \sum\limits_{i = 1}^n  {{\Delta _{ - P}}} \left( {{a_{i + 1}} - {a_i}} \right) \le  - n\delta . 
\end{equation}
It is clear that there exists  $n_0 \in  \mathbb{N}$ such that
\begin{equation}\label{AQDB9}  - {n_0}\delta  + {\Delta _{ - P}}\left( {{a_1}} \right) <  - \lambda .
\end{equation}
Thanks to (\ref{AQDB4}),  (\ref{AQDB8}) and  Remark \ref{SQBY}, we have
\begin{eqnarray*}
	- \lambda  &\le& \mathop {\inf }\limits_{a \in A} {\Delta _{ - P}}(a) \le {\Delta _{ - P}}\left( {{a_{{n_0} + 1}}} \right) \\
	&\le& {\Delta _{ - P}}\left( {{a_{{n_0} + 1}} - {a_1}} \right) + {\Delta _{ - P}}\left( {{a_1}} \right) \le  - {n_0}\delta  + {\Delta _{ - P}}\left( {{a_1}} \right),
\end{eqnarray*}
which contradicts (\ref{AQDB9}).   This completes the proof.   \hfill$\Box$

\begin{remark} \label{OFErem} In view of Theorem \ref{BstEsharp}, the assumptions ``there exist a closed convex cone $P$ with $P \ne Y$ and $\delta>0$ such that $\delta {B_Y} + E \subseteq P$, and there exists $\beta>0$ such that $\beta {B_Y} + B \subseteq P$'' are equivalent to \(B^{st}\cap {E^\#}\ne\emptyset\).  It follows from  Remark  \ref{RdDFxl}  that
	$C	\subseteq \operatorname{cl}P =  P$.  It is clear that if $A$ is $C$-bounded, then $A$ is $P$-bounded.
	Therefore, Theorem 3.3(ii) of \cite{Han2026W} can be derived from Theorem \ref{OFE}.
\end{remark}

\bmhead{Authors' contributions}

Yu Han contributed to conceptualization, methodology and writing.

\bmhead{Conflict of interest}

No potential conflict of interest was reported by the author.



\end{document}